\documentclass[10pt,a4paper]{article}
\usepackage[T1]{fontenc}
\usepackage{lmodern}
\usepackage{geometry}
\usepackage{amsmath,amssymb,amsthm,mathtools}
\usepackage{microtype,booktabs,array}
\usepackage{xcolor}
\usepackage[numbers,sort&compress]{natbib}
\usepackage{xurl}
\usepackage[colorlinks=true,linkcolor=blue!55!black,citecolor=blue!55!black,urlcolor=blue!55!black]{hyperref}
\hypersetup{
  pdftitle={Pythagoras Numbers of Ternary Forms},
  pdfauthor={Wenqi Zhu; Sizhe Cui; Jingjing Wei; Kai Zou; Ping Nie},
  pdfsubject={MSC 2020: 14P10, 11E25, 13H10},
  pdfkeywords={sums of squares, Pythagoras number, ternary forms, Gorenstein ideals, Lean 4, formalization}
}

\newtheorem{theorem}{Theorem}[section]
\newtheorem{proposition}[theorem]{Proposition}
\newtheorem{lemma}[theorem]{Lemma}
\newtheorem{corollary}[theorem]{Corollary}
\theoremstyle{definition}

\theoremstyle{remark}
\newtheorem{remark}[theorem]{Remark}
\numberwithin{equation}{section}

\newcommand{\R}{\mathbb R}
\newcommand{\C}{\mathbb C}
\newcommand{\PP}{\mathbb P}

\newcommand{\Sring}{S}
\newcommand{\py}{\operatorname{py}}
\newcommand{\Pos}{\operatorname{pos}}
\newcommand{\Neg}{\operatorname{neg}}
\newcommand{\Hom}{\operatorname{Hom}}
\newcommand{\rank}{\operatorname{rank}}

\newcommand{\Gr}{\operatorname{Gr}}

\newcommand{\Tor}{\operatorname{Tor}}

\newcommand{\hh}{\langle h\rangle_{2d}}

\title{Pythagoras Numbers of Ternary Forms}
\author{Wenqi Zhu \and Sizhe Cui \and Jingjing Wei \and Kai Zou \and Ping Nie}
\date{}

\begin{document}
\maketitle

\begin{abstract}
Let $\Sigma_{2d}$ be the cone of sums of squares in the space of real ternary forms of degree $2d$.
We prove that every element of $\Sigma_{2d}$ is a sum of $d+1$ squares for every $d\geq2$.
Together with Scheiderer's lower bound, this gives $\py(3,2d)=d+1$ for all $d\geq2$.
The proof combines a binary index lemma, proved by a graded matrix factorization, with a Tor calculation for
Gorenstein ideals and the boundary-index geometry of the sum-of-squares map.
We also prove $\py(X)=7$ for the smooth model four-fold
$X=\{(x,y)\in\PP^2\times\PP^3:x_1y_1+x_2y_2+x_3y_3=0\}$.
\end{abstract}


\section{Introduction}

\begin{theorem}[Blekherman--Dunbar--Sinn conjecture]
For every integer $d\geq2$,
\[
  \py(3,2d)=d+1.
\]
Equivalently, every sum of squares of real ternary forms of degree $d$ is a sum of $d+1$ squares, and $d+1$
is best possible.
\end{theorem}

\begin{theorem}[Model four-fold]
Let
\[
 X=\{(x,y)\in\PP^2\times\PP^3:x_1y_1+x_2y_2+x_3y_3=0\}.
\]
Every sum of squares of bilinear forms on $X$ is a sum of at most seven squares. In fact $\py(X)=7$.
\end{theorem}

The upper bound $\py(3,2d)\leq d+2$ was known in general, while the equality $d+1$ had previously been
established through degree $12$; see \cite{BDS,Sch}. The argument below is uniform in the degree and does not
require a classification of degree types. The model four-fold is an independent application of the boundary method;
it is not used in the proof of Theorem~1.1.

We work over $\R$ and write
\[
  \Sring=\R[x_1,x_2,x_3],\qquad S_k=\Sring_k,\qquad
  N_k=\dim S_k=\frac{(k+1)(k+2)}2,
\]
with $N_k=0$ for $k<0$. Let $\Sigma_{2d}\subset S_{2d}$ be the cone of sums of squares and define
\[
  \Phi_d:S_d^{d+1}\longrightarrow S_{2d},\qquad
  \Phi_d(h_0,\ldots,h_d)=\sum_{k=0}^d h_k^2.
\]
The number $\py(3,2d)$ is the least $r$ such that every element of $\Sigma_{2d}$ is a sum of $r$ squares of
forms in $S_d$. For a real projective variety $X$ with coordinate ring $R$, $\py(X)$ is the least $r$ such that
every sum of squares of elements of $R_1$ is, in $R_2$, a sum of $r$ such squares.
For $0\ne L\in S_{2d}^*$ put $Q_L(a,b)=L(ab)$ on $S_d$, let $J=I(L)$ be the Gorenstein ideal
\[
  J_e=\{f\in S_e:L(fS_{2d-e})=0\}\quad(e\leq2d),
  \qquad J_e=S_e\quad(e>2d),
\]
and set $A=S/J$, $T(i)=\dim A_i$. Thus $T(i)=T(2d-i)$, $T(2d)=1$, and the pairings
$A_i\times A_{2d-i}\to\R$ induced by $L$ are perfect. We use
\[
  DT(i)=T(i)-T(i-1),\qquad D^2T(i)=T(i)-2T(i-1)+T(i-2),
\]
where $T(i)=0$ for $i<0$. If the form induced by $Q_L$ on $A_d$ is nondegenerate, its inertia is denoted
$(n_+,n_-)$; for any real quadratic form $q$, $\Pos(q)$ and $\Neg(q)$ denote its positive and negative indices.

The proof is organized as follows. Section~\ref{sec:main-proof} proves the ternary theorem. Section~\ref{sec:model}
proves the model four-fold extension. The final section records the exact verification, the formal verification, and
the scope of the computer-assisted checks.

\section{The binary index lemma and the main proof}\label{sec:main-proof}

We first state the three internal ingredients that drive the argument.

\begin{theorem}[Binary index lemma]\label{thm:binary}
Let $L\in S_{2d}^*$, let $0\leq k_i\leq d$ for $1\leq i\leq s$, and let $\Pi=(\Pi_{ij})$ be a symmetric
$s\times s$ matrix whose $(i,j)$ entry is a form of degree $k_i+k_j$ in the two linear forms $x_1,x_2$.
Assume that $\Pi(x_1,x_2)$ is positive semidefinite for every real $(x_1,x_2)$. On
$E=\bigoplus_i S_{d-k_i}$ define
\[
 q(e)=L\!\left(\sum_{i,j}\Pi_{ij}e_ie_j\right).
\]
Then
\[
 \Pos(q)\leq s\Pos(Q_L),\qquad \Neg(q)\leq s\Neg(Q_L).
\]
\end{theorem}

\begin{theorem}[Index bound]\label{thm:index-bound}
Let $0\ne L\in S_{2d}^*$, $J=I(L)$, and suppose that $J_d$ contains a form which does not vanish at a real point
$c\in\PP^2$. Let $h_0,\ldots,h_d\in J_d$ be linearly independent, let $U=\langle h_0,\ldots,h_d\rangle$, and let
$\beta$ range over the degree-zero $S$-linear maps $J\to A$. Then
\[
 F(\beta)=\sum_{k=0}^d L\bigl(\beta(h_k)^2\bigr)
\]
satisfies
\[
 \Pos(F)\leq (d+1-DT(d))n_+,
 \qquad
 \Neg(F)\leq (d+1-DT(d))n_-.
\]
The independent list in the statement entails $\dim J_d\geq d+1$.
\end{theorem}

\begin{proposition}[The Hilbert-function identity]\label{prop:DT}
Let $J=I(L)$ be a codimension-three Gorenstein ideal with socle degree $2d$, and let its minimal generator degrees
be $q_1,\ldots,q_s$. Then
\[
 2DT(d)=\#\{i:q_i\leq d+1\}-\#\{i:q_i\geq d+2\}-1\geq0.
\]
If $DT(d)=0$, the generators of degree at most $d+1$ have a common zero in $\PP^2(\C)$.
\end{proposition}

\subsection{The boundary framework}

We use the boundary framework for sums of squares from \cite{BDS}. Suppose, for contradiction, that
$\py(3,2d)>d+1$ for some $d\geq3$. Then
\[
 M=\partial\overline{\operatorname{int}(\operatorname{im}\Phi_d)}\cap\operatorname{int}(\Sigma_{2d})
\]
is nonempty and contains a semialgebraic set of dimension $N_{2d}-1$ \cite[Lemma 2.1 and the proof of Proposition 2.2]{BDS}.
At a generic point $p\in M$ there are
$h=(h_0,\ldots,h_d)$ and a functional $L$ such that
\[
 p=\sum_{k=0}^d h_k^2,\qquad
 \hh:=\sum_{k=0}^d h_kS_d=\ker L=T_pM,
 \qquad J=I(L).
\]
The following properties are the precise form of the boundary input \cite[Propositions 2.2, 3.1, 3.3(1)--(4),
Lemma 3.4]{BDS}.

\begin{enumerate}
\item[(B1)] $h_k\in J_d$, $J_{2d}=\ker L=\hh$, and $U=\langle h_0,\ldots,h_d\rangle$ has no common zero in $\PP^2(\C)$.
\item[(B2)] The sign of $L$ may be chosen so that
\[
 L\!\left(\sum_{k=0}^d a_k^2\right)\leq0
 \quad\text{whenever }\sum_{k=0}^d a_kh_k=0,
\]
with equality only when every $a_k\in J_d$.
\item[(B3)] Neither $L$ nor $-L$ is nonnegative on $\Sigma_{2d}$; hence $n_+,n_-\geq1$.
\item[(B4)] The forms $h_0,\ldots,h_d$ are linearly independent.
\end{enumerate}

For completeness, we recall the two points in (B1) and (B2) that are needed in the genericity argument. A common
zero of the $h_k$ is a singular point of $p=\sum h_k^2$. For a fixed non-real point, singularity imposes six
independent real linear conditions on $S_{2d}$ (for $2d\geq3$), so forms singular at some non-real point form a set
of dimension at most $N_{2d}-2$. Thus a generic point in the $(N_{2d}-1)$-dimensional part of $M$ avoids non-real
common zeros. A real common zero is excluded by
$p\in\operatorname{int}(\Sigma_{2d})$. This proves base-point freeness.

For (B2), fix an inner product on $S_{2d}$ with norm $\|\cdot\|$, write $L=\langle f,\cdot\rangle$ with $f$
independent of $\varepsilon$ and the sign in \cite[Proposition 3.1]{BDS}, and put $q=p+\varepsilon f$. Write
\[
 Q(a)=\left\|\sum_k a_kh_k\right\|^2,
 \qquad R(a)=-2L\!\left(\sum_ka_k^2\right).
\]
The local minimization in the boundary argument takes place over a neighborhood in $M$, whereas the perturbations
must lie in $\operatorname{im}\Phi_d$. Choose a tubular neighborhood in which $M$ is a smooth graph and
$\operatorname{im}\Phi_d$ is the closed side. Let $B=\operatorname{im}\Phi_d\setminus\overline{\operatorname{int}(\operatorname{im}\Phi_d)}$;
the set $B$ does not meet $M$, its dimension is at most $N_{2d}-1$, and its closure meets $M$ in dimension at most
$N_{2d}-2$. Since $\Phi_d$ is proper, the image is closed and, near the generic point, agrees with the closed side.
By the choice of sign in \cite[Proposition 3.1]{BDS}, $q=p+\varepsilon f$ lies on the open side, and every nearby segment
$[q,g]$ with $g\in\operatorname{im}\Phi_d$ meets $M$ at a point $g'$ in the neighborhood of \cite[Proposition 3.1]{BDS}
with $\|q-g'\|\leq\|q-g\|$. Take the tubular neighborhood with radius independent of $\varepsilon$.
Thus $p$ minimizes the distance to the image locally. The second-order term along $h+ta$ is $4Q(a)+\varepsilon R(a)$, so
$Q+\varepsilon R\geq0$ for small positive $\varepsilon$. If $v$ is a syzygy with $v^TQv=v^TRv=0$, positivity gives
$Qv=0$ and then $(Q+\varepsilon R)v=0$, hence $Rv=0$; this is exactly the equality statement in (B2).

Put $W=A_d^{d+1}$ and
\[
 F_W(\phi)=\sum_kL(\phi_k^2),\quad
 \operatorname{Syz}=\left\{a\in S_d^{d+1}:\sum_ka_kh_k=0\right\},
\]
let $N$ be the image of $\operatorname{Syz}$ in $W$, and define
\[
 N^\perp=\left\{\phi\in W:\sum_kL(\phi_ka_k)=0\text{ for all }a\in\operatorname{Syz}\right\}.
\]
\begin{lemma}[Boundary functional]
\label{lem:boundary-functional}
For $\phi\in N^\perp$ there is a unique linear functional $\lambda_\phi:J_{2d}\to\R$ with
\[
 \lambda_\phi\!\left(\sum_ka_kh_k\right)=\sum_kL(\phi_ka_k),
\]
which vanishes on $UJ_d$, and $\phi\mapsto\lambda_\phi$ is an isomorphism
$N^\perp\to(J_{2d}/UJ_d)^*$. In particular,
\[
 \dim N^\perp=N_{2d}-1-\dim(UJ_d).
\]
\end{lemma}

\begin{proof}
The functional is well defined because $J_{2d}=\langle h\rangle_{2d}$ and $\phi\in N^\perp$: a relation among the
$h_k$ is a syzygy, and its pairing with $\phi$ is zero. If $a_k\in J_d$, perfect duality gives
$L(\phi_ka_k)=0$, so $\lambda_\phi$ vanishes on $UJ_d$. If $\lambda_\phi=0$, then
$L(\phi_ka)=\lambda_\phi(ah_k)=0$ for every $a\in S_d$, hence $\phi_k=0$ in $A_d$; the map is injective.
Conversely, let $\lambda$ vanish on $UJ_d$. For each $k$, the functional $a\mapsto\lambda(ah_k)$ on $S_d$
vanishes on $J_d$, so perfect duality gives a unique $\phi_k\in A_d$ with
$\lambda(ah_k)=L(\phi_ka)$. The resulting $\phi$ lies in $N^\perp$ and satisfies $\lambda_\phi=\lambda$.
\end{proof}

\begin{proposition}[Boundary index]
\label{prop:boundary-index}
$F_W$ is nondegenerate with inertia $((d+1)n_+,(d+1)n_-)$, is negative definite on $N$, and
\[
 \Pos(F_W|_{N^\perp})=(d+1)n_+.
\]
\end{proposition}

\begin{proof}
The form on $W=A_d^{d+1}$ is the orthogonal sum of $d+1$ copies of the nondegenerate form induced by $L$ on
$A_d$, so its inertia is $((d+1)n_+,(d+1)n_-)$. The strict equality statement in (B2) says precisely that its
restriction to $N$ is negative definite. Therefore $W=N\oplus N^\perp$, and removing the negative directions in
$N$ leaves all $(d+1)n_+$ positive directions in $N^\perp$.
\end{proof}

\begin{proposition}[Constant-rank lift]
\label{prop:constant-rank-lift}
There is an open dense semialgebraic subset $M'\subset M$ such that, for $p\in M'$ and $h=\sigma(p)$ and every
$\phi\in N^\perp$,
there are $C^1$ curves $L_t\in S_{2d}^*$ and $h(t)\in S_d^{d+1}$ with $L_0=L$, $h(0)=h$, constant Hilbert
function $T$ for $J(t):=I(L_t)$, $h_k(t)\in J(t)_d$, $h_k'(0)=\phi_k\bmod J_d$, and
$\lambda_\phi=-L_0'$ on $J_{2d}$.
\end{proposition}

\begin{proof}
By semialgebraic choice there is a semialgebraic section $\sigma$ of $\Phi_d$ over a dense subset of $M$ with
$\langle\sigma(p)\rangle_{2d}=T_pM$. It is Nash on an open dense subset $M_1$, which we choose so that (B1)--(B4)
hold, $p\mapsto L_p$ is Nash after normalizing $|L_p|=1$ and choosing the sign in (B2), and the Hilbert function
$T$ of $I(L_p)$, $\dim(U_pJ(p)_d)$, and the rank of
$\gamma:p\mapsto[L_p]\in\PP(S_{2d}^*)$ are locally constant. Fix $p\in M_1$ and set $h=\sigma(p)$.

Let $v\in T_pM$, choose a $C^1$ curve $p(t)$ in $M_1$ with velocity $v$, and put
$h(t)=\sigma(p(t))$, $L_t=L_{p(t)}$, and
$D(v)=(h_k'(0)\bmod J_d)_k\in W$. The map $D$ is linear in $v$.

\emph{Claim 1.} $D(v)\in N^\perp$ and $\lambda_{D(v)}=-L_0'|_{J_{2d}}$.
Differentiating $L_t(c h_k(t))=0$ for $c\in S_d$ gives
$L_0'(ch_k)+L(ch_k'(0))=0$. Summing with coefficients $a_k$ gives
$\sum_kL(a_kh_k'(0))=-L_0'(\sum_ka_kh_k)$, which vanishes for $a\in\operatorname{Syz}$ and proves the claim.

\emph{Claim 2.} $D(v)=0$ if and only if $d\gamma_p(v)=0$.
By Lemma~\ref{lem:boundary-functional}, $D(v)=0$ if and only if $L_0'$ vanishes on $J_{2d}=\ker L$, which is
equivalent to $L_0'\in\R L$, exactly the condition that the derivative of $[L_t]$ vanish.

\emph{Claim 3.} $\ker d\gamma_p\subset UJ_d$.
If $D(v)=0$, then $h_k'(0)\in J_d$ and
$v=p'(0)=2\sum_kh_kh_k'(0)\in UJ_d$.

Claim 3 and $\dim T_pM=N_{2d}-1$ give
\[
 \rank d\gamma_p\geq N_{2d}-1-\dim(UJ_d)=\dim N^\perp,
\]
while $\rank d\gamma_p=\dim D(T_pM)\leq\dim N^\perp$ by Claim 1. Hence
$D(T_pM)=N^\perp$. Given $\phi\in N^\perp$, choose $v$ with $D(v)=\phi$ and use the curves just constructed.
\end{proof}

\subsection{Proof of the binary index lemma}

\begin{proof}[Proof of Theorem~\ref{thm:binary}]
Set
\[
 \Pi^\varepsilon=\Pi+\varepsilon\,\operatorname{diag}\bigl((x_1^2+x_2^2)^{k_i}\bigr),
 \qquad \varepsilon>0.
\]
It is positive definite away from the origin, has the same degrees, and converges coefficientwise to $\Pi$.
A subspace on which $q$ is positive definite remains positive definite for $q^\varepsilon$ for sufficiently small
$\varepsilon$, and similarly for negative definiteness. It is therefore enough to treat the positive-definite case.

By Lemma~\ref{lem:factor} there is an $s\times s$ matrix $C$ of complex binary forms, with column $i$ of degree $k_i$,
such that $C^*C=\Pi$. Write $C=C_1+\sqrt{-1}C_2$ with real matrices. Since $\Pi$ is real,
\[
 C_1^TC_1+C_2^TC_2=\Pi,
 \qquad C_1^TC_2=C_2^TC_1. \tag{2.1}\label{eq:real-factor}
\]
Define
\[
 G:E\oplus E\longrightarrow S_d^s\oplus S_d^s,
 \qquad G(e,e')=(C_1e-C_2e',C_2e+C_1e').
\]
The identity in \eqref{eq:real-factor} gives
\[
 \lVert C_1e-C_2e'\rVert^2+\lVert C_2e+C_1e'\rVert^2
 =e^T\Pi e+e'^T\Pi e'.
\]
After applying $L$, $q\oplus q$ is the pull-back of $Q_L^{\oplus 2s}$. A pull-back cannot increase either index,
so $2\Pos(q)\leq2s\Pos(Q_L)$ and $2\Neg(q)\leq2s\Neg(Q_L)$.
\end{proof}

If $e_i$ is changed by an element of $J_{d-k_i}$, then $e^T\Pi e$ changes by an element of $J_{2d}$ and the
entries of $C_1e,C_2e$ change by elements of $J_d$. Thus the same argument applies on
$\bigoplus_iA_{d-k_i}$ with the inertia of the induced form on $A_d$.

\subsection{Generators over a pencil}

Let $c\in\PP^2(\R)$ and choose coordinates with $c=(0:0:1)$. Put
\[
 R_c=\R[x_1,x_2],\quad m=(x_1,x_2)R_c,\quad m_1=\langle x_1,x_2\rangle,\quad y=x_3.
\]

\begin{lemma}\label{lem:tor}
Suppose $0\leq i\leq2d+2$ and some element of $J_{2d-i+2}$ does not vanish at $c$. Then
\[
 \dim J_i/m_1J_{i-1}=1-D^2T(i).
\]
\end{lemma}

\begin{proof}
The ring $S=R_c[y]$ is a free $R_c$-module. Tensoring $0\to J\to S\to A\to0$ with $R_c/m$ gives
\[
 0\to\Tor_1^{R_c}(A,\R)\to J/mJ\to \R[y]\to A/mA\to0.
\]
The degree-$i$ part of $J/mJ$ is $J_i/m_1J_{i-1}$. The Koszul complex of $(x_1,x_2)$ has Euler characteristic
$D^2T(i)$ in degree $i$, so
\[
 \dim(J/mJ)_i=1-D^2T(i)+\dim(0:_Am)_{i-2}.
\]
By the perfect pairings, $g\in A_j$ is annihilated by $m$ exactly when it is orthogonal to
$m_1A_{2d-j-1}$, and consequently
\[
 \dim(0:_Am)_j=\dim(A/mA)_{2d-j}.
\]
Now $(A/mA)_e=S_e/(J_e+m_1S_{e-1})$ vanishes exactly when an element of $J_e$ has a nonzero coefficient of $y^e$,
that is, when an element of $J_e$ does not vanish at $c$. Apply this with $j=i-2$ and $e=2d-i+2$.
\end{proof}

\begin{corollary}\label{cor:generators}
If some $u\in J_d$ satisfies $u(c)\ne0$, then the conclusion of Lemma~\ref{lem:tor} holds for $0\leq i\leq d+2$.
Let $M_c$ be the $R_c$-submodule generated by $J_0+\cdots+J_{d-1}$. Then:
\begin{enumerate}
\item $M_c$ is minimally generated by
\[
 \sigma=\sum_{i=0}^{d-1}(1-D^2T(i))=d-DT(d-1)
\]
homogeneous elements $a_1,\ldots,a_\sigma$, with $a_i\in J_{d-k_i}$ and $k_i\geq1$;
\item $(M_c)_d=m_1J_{d-1}$ has dimension $\dim J_d-1+D^2T(d)$, and each of its elements is a sum
 $\sum_im_ia_i$ with $m_i$ a binary form of degree $k_i$ in $x_1,x_2$.
\end{enumerate}
\end{corollary}

\begin{proof}
For $e\geq d$, the form $y^{e-d}u\in J_e$ does not vanish at $c$, so Lemma~\ref{lem:tor} applies. The graded
Nakayama lemma gives the number of minimal generators, using
$\sum_{i=0}^{d-1}D^2T(i)=DT(d-1)$. Moreover,
$(M_c)_d=m_1J_{d-1}$ and the quotient $J_d/m_1J_{d-1}$ has dimension $1-D^2T(d)$, which gives both claims.
\end{proof}

\subsection{Proof of the index bound}

\begin{proof}[Proof of Theorem~\ref{thm:index-bound}]
Let $U_c=U\cap m_1J_{d-1}$ and $r=\dim U_c$. Since $U$ and $m_1J_{d-1}$ are subspaces of $J_d$,
\[
 r\geq(d+1)+(\dim J_d-1+D^2T(d))-\dim J_d=d+D^2T(d),
\]
and hence
\[
 r-\sigma\geq D^2T(d)+DT(d-1)=DT(d). \tag{2.2}\label{eq:r-minus-sigma}
\]
The form $F$ is invariant under an orthogonal change of the $h_k$, since if $h'=hO$ with $O$ orthogonal then
$\sum_kL(\beta(h'_k)^2)=\sum_kL(\beta(h_k)^2)$. Thus, after an orthogonal change of the $h_k$, assume
$h_0,\ldots,h_{r-1}$ is a basis of $U_c$. By
Corollary~\ref{cor:generators}, write
\[
 h_k=\sum_im_{ki}a_i\qquad(k<r),
\]
where $m_{ki}$ has degree $k_i$ in $x_1,x_2$. Let $M_c=(m_{ki})$ and $\Pi=M_c^TM_c$. Then $\Pi$ is a positive
semidefinite binary matrix of the required degrees. For an $S$-linear $\beta$ put $e_i=\beta(a_i)\in A_{d-k_i}$.
The first $r$ terms in $F$ equal
\[
 q(e)=L(e^T\Pi e).
\]
Thus $F$ is the pull-back of $q\oplus Q_L^{\oplus(d+1-r)}$. The quotient form of Theorem~\ref{thm:binary} gives
\[
 \Pos(F)\leq(\sigma+d+1-r)n_+
 \leq(d+1-DT(d))n_+,
\]
by \eqref{eq:r-minus-sigma}; the negative index is identical.
\end{proof}

\subsection{Proof of the Hilbert-function proposition}

\begin{proof}[Proof of Proposition~\ref{prop:DT}]
By the Buchsbaum--Eisenbud structure theorem \cite{BE}, the minimal free resolution of $A$ has the form
\[
 0\to S(-2d-3)\to\bigoplus_iS(-p_i)\to\bigoplus_iS(-q_i)\to S\to A\to0,
 \qquad p_i=2d+3-q_i,
\]
where the number of generators is odd, the middle map is alternating, its $(i,j)$ entry has degree
$2d+3-q_i-q_j$ (and is zero when this degree is nonpositive), and the generator of degree $q_i$ is, up to a
nonzero scalar, the Pfaffian obtained by deleting row and column $i$. Therefore
\[
 (1-t)^3\sum_kT(k)t^k=1-\sum_it^{q_i}+\sum_it^{p_i}-t^{2d+3},
\]
so
\[
 D^2T(k)=1-\#\{q_i\leq k\}+\#\{p_i\leq k\}.
\]
At $k=d+1$, symmetry gives $\#\{p_i\leq d+1\}=\#\{q_i\geq d+2\}$ and
$D^2T(d+1)=-2DT(d)$, proving the formula.

Let $L_o=\{i:q_i\leq d+1\}$ and $H_i=\{i:q_i\geq d+2\}$. The set $L_o$ is nonempty, for otherwise
$T(d+1)=N_{d+1}>N_{d-1}\geq T(d-1)$, contrary to symmetry. The alternating Buchsbaum--Eisenbud matrix has a zero
$H_i\times H_i$ block. If $|H_i|\geq|L_o|+1$, deleting a row and column belonging to $L_o$ leaves an even matrix
with a zero principal block larger than half its size, so its Pfaffian vanishes. This contradicts minimality of the
corresponding generator. Hence $|H_i|\leq|L_o|-1$, and $DT(d)\geq0$.

If $DT(d)=0$, then $|H_i|=|L_o|-1$. For $i\in L_o$, the Pfaffian after deleting row $i$ is, up to sign, a maximal
minor of the $|L_o|\times(|L_o|-1)$ block $Y$ joining $L_o$ to $H_i$. Let $D_0$ be the determinantal variety of matrices
of rank at most $|L_o|-2$; it is irreducible of codimension two. The preimage $Z=Y^{-1}(D_0)$ contains the origin,
and the affine dimension theorem gives a component of dimension at least one. Homogeneity makes $Z$ stable under
scaling, so it contains a nonzero point. At the corresponding point of $\PP^2(\C)$ all maximal minors vanish, which
is the required common zero.
\end{proof}

\begin{remark}\label{rem:DT-line}
The proof of Theorem~1.1 uses Proposition~\ref{prop:DT} only through two of its consequences, which hold for every
$d\geq1$ and every $0\ne L\in S_{2d}^*$:
\begin{enumerate}
\item[(a)] $DT(d)\geq0$;
\item[(b)] if $DT(d)=0$, then the forms in $J_d$ have a common zero in $\PP^2(\C)$.
\end{enumerate}
Both follow from Proposition~\ref{prop:DT}: (a) is part of its first assertion, and (b) follows from its last
assertion, because $J$ is generated by its minimal generators, so every element of $J_d$ is a combination, with
coefficients in $S$, of the generators of degree at most $d$. Statement (b) concerns all of $J_d$; it is weaker than
the last assertion of Proposition~\ref{prop:DT}, and it suffices in the proof of Theorem~1.1, where it is applied to
$U\subseteq J_d$. We now prove (a) and (b) directly, without the Buchsbaum--Eisenbud structure theorem and without the
codimension of determinantal varieties, by restricting the forms of $J_d$ and $J_{d+1}$ to a line of $\PP^2$ and
using the duality between $A_i$ and $A_{2d-i}$ for $i=d-1,d,d+1$.

\smallskip\noindent\emph{Setting.}
Let $K$ be $\R$ or $\C$, and let $S_k^K$ be the space of forms of degree $k$ in $x_1,x_2,x_3$ with coefficients in
$K$, so that $S_k^\R=S_k$. For $K=\R$ let $L_\R=L$, and for $K=\C$ let $L_\C$ be the $\C$-linear extension of $L$ to
$S_{2d}^\C$. Put $J_k^K=\{f\in S_k^K:L_K(fS_{2d-k}^K)=0\}$ for $k\leq2d$, so that $J_k^\R=J_k$. If
$f=g+\sqrt{-1}\,h$ with $g,h\in S_k^\R$, then $f\in J_k^\C$ if and only if $g,h\in J_k^\R$, because $S_{2d-k}^\C$ is
spanned by $S_{2d-k}^\R$ and $L_\C$ is real on $S_{2d}^\R$. Hence $\dim_\C J_k^\C=\dim_\R J_k^\R=N_k-T(k)$. Until $K$
is specified in the proofs of (a) and (b), it is either field; we write $S_k$, $J_k$ and $L$ for $S_k^K$, $J_k^K$
and $L_K$, and take dimensions over $K$. We use that $\lambda J_k\subseteq J_{k+1}$ for every linear form $\lambda$ and $k<2d$, that $N_{k+1}-N_k=k+2$, and
the duality $T(d+1)=T(d-1)$.

\smallskip\noindent\emph{Restriction to a line.}
Let $z_\infty,z_0\in K^3$ be linearly independent, let $\ell\neq0$ be a linear form vanishing at $z_\infty$ and $z_0$,
and let $\ell_\infty,\ell_0$ be linear forms with $\ell_\infty(z_\infty)=\ell_0(z_0)=1$ and
$\ell_\infty(z_0)=\ell_0(z_\infty)=0$. For a form $f$ put $\rho(f)=f(tz_\infty+z_0)\in K[t]$. If $f\in S_k$, then
$\rho(f)$ has degree at most $k$ and its coefficient of $t^k$ is $f(z_\infty)$. The map $\rho$ is multiplicative, and
$\rho(\ell_\infty)=t$, $\rho(\ell_0)=1$, $\rho(\ell)=0$. Hence $\rho(\ell_\infty^j\ell_0^{k-j})=t^j$, so $\rho$ maps
$S_k$ onto the space $K[t]_{\leq k}$ of polynomials of degree at most $k$; its kernel on $S_{k+1}$ contains $\ell S_k$
and has dimension $N_{k+1}-(k+2)=N_k=\dim\ell S_k$, so it equals $\ell S_k$. Since multiplication by $\ell$ is
injective, for every subspace $W\subseteq S_{k+1}$ we obtain
\[
 \dim\rho(W)+\dim(W:\ell)=\dim W,\qquad (W:\ell)=\{u\in S_k:\ell u\in W\}. \tag{2.3}\label{eq:rank-nullity-line}
\]

\smallskip\noindent\emph{The restriction identity.}
For every line as above,
\[
 \dim\rho(J_{d+1})=\dim\rho(J_d)+1+DT(d). \tag{2.4}\label{eq:restriction-identity}
\]
Indeed, $(J_d:\ell)\subseteq S_{d-1}$ and $(J_{d+1}:\ell)\subseteq S_d$ are the left and the right kernel of the
bilinear form $(u,g)\mapsto L(\ell ug)$ on $S_{d-1}\times S_d$, so they have the same codimension:
$N_{d-1}-\dim(J_d:\ell)=N_d-\dim(J_{d+1}:\ell)$. Subtracting \eqref{eq:rank-nullity-line} for $W=J_d$ from
\eqref{eq:rank-nullity-line} for $W=J_{d+1}$ gives
$\dim\rho(J_{d+1})-\dim\rho(J_d)=\dim J_{d+1}-\dim J_d-(N_d-N_{d-1})$, and $\dim J_k=N_k-T(k)$,
$N_d-N_{d-1}=d+1$ and $T(d+1)=T(d-1)$ turn the right-hand side into $1+T(d)-T(d-1)$. Moreover, for $f\in J_d$ we
have $t\rho(f)=\rho(\ell_\infty f)$ and $\rho(f)=\rho(\ell_0f)$ with $\ell_\infty f,\ell_0f\in J_{d+1}$, so
\[
 t\rho(J_d)+\rho(J_d)\subseteq\rho(J_{d+1}). \tag{2.5}\label{eq:growth-containment}
\]

\smallskip\noindent\emph{Binary subspaces.}
Let $F$ be a field and $V\subseteq F[t]_{\leq k}$ a subspace.
(i) If $V\ne0$, then $\dim(tV+V)>\dim V$.
(ii) If $F$ is algebraically closed, $0\ne V\ne F[t]_{\leq k}$ and $\dim(tV+V)\leq\dim V+1$, then either the elements
of $V$ have a common root in $F$, or $V\subseteq F[t]_{\leq k-1}$.
For (i): otherwise $tV\subseteq tV+V=V$, so $t^jf\in V$ for all $j$ and every $0\ne f\in V$, which is impossible
because the degrees in $V$ are bounded. We prove (ii) by induction on $k$. For $k=0$ there is no such $V$, since
$\dim F[t]_{\leq0}=1$. Let $k\geq1$ and $W=\{w\in V:tw\in V\}$. Then $tV\cap V=tW$, and multiplication by $t$ is
injective, so $\dim(tV+V)=2\dim V-\dim W$ and the hypothesis gives $\dim W\geq\dim V-1$. If $W=0$, then $V=Fv$ with
$v\ne0$; either $\deg v\leq k-1$, or $\deg v=k\geq1$ and a root of $v$ is a common root of $V$. If $W\ne0$, then
$W\subseteq F[t]_{\leq k-1}$ because $tW\subseteq F[t]_{\leq k}$, and $tW+W\subseteq V$. By (i),
$\dim V\geq\dim(tW+W)>\dim W\geq\dim V-1$, so $tW+W=V$ and $\dim(tW+W)=\dim W+1$. Moreover
$W\ne F[t]_{\leq k-1}$, for otherwise $V=tW+W=F[t]_{\leq k}$. By induction, either the elements of $W$ have a common
root $s$, and then so has every element $tw+w'$ ($w,w'\in W$) of $V$, or $W\subseteq F[t]_{\leq k-2}$, and then
$V=tW+W\subseteq F[t]_{\leq k-1}$.

\smallskip\noindent\emph{Proof of (a).}
Take $K=\R$. Since $\dim J_{d+1}=N_{d+1}-T(d-1)\geq N_{d+1}-N_{d-1}>0$, there are $f\in J_{d+1}$ and $z_\infty\in\R^3$
with $f(z_\infty)\neq0$; complete $z_\infty$ to a line as above. The coefficient of $t^{d+1}$ in $\rho(f)$ is
$f(z_\infty)\ne0$, so $\rho(J_{d+1})\ne0$. If $\rho(J_d)=0$, this gives $\dim\rho(J_{d+1})\geq\dim\rho(J_d)+1$;
otherwise the same inequality follows from \eqref{eq:growth-containment} and (i). By
\eqref{eq:restriction-identity}, $DT(d)\geq0$.

\smallskip\noindent\emph{Proof of (b).}
Let $DT(d)=0$ and $n=T(d)=T(d-1)=T(d+1)$. Then $n\geq1$: otherwise $J_d=S_d$, and $L$ vanishes on $S_{2d}$, which is
spanned by products of two forms of degree $d$. Take $K=\C$. Multiplication by $x_1$ and by $x_2$ maps $J_{d-1}$ into
$J_d$ and induces linear maps $\chi_1,\chi_2:S_{d-1}/J_{d-1}\to S_d/J_d$ between spaces of the same dimension
$n\geq1$. If $\chi_2$ is not injective, choose $u\in S_{d-1}\setminus J_{d-1}$ whose class lies in its kernel, and
put $\ell=x_2$. Otherwise $\chi_2$ is bijective, $\chi_2^{-1}\chi_1$ has an eigenvalue $\mu\in\C$ with an
eigenvector $u+J_{d-1}\ne0$, and we put $\ell=x_1-\mu x_2$. In both cases $\ell u\in J_d$ and $u\notin J_{d-1}$.
Choose a basis $z_\infty,z_0$ of the kernel of $\ell$ on $\C^3$, so that $\ell=0$ is the line through $z_\infty$ and
$z_0$, and put $V=\rho(J_d)\subseteq\C[t]_{\leq d}$. By \eqref{eq:restriction-identity} and
\eqref{eq:growth-containment}, $\dim(tV+V)\leq\dim V+1$. Moreover $V\ne\C[t]_{\leq d}$: otherwise
\eqref{eq:rank-nullity-line} would give $\dim(J_d:\ell)=N_d-n-(d+1)=N_{d-1}-n=\dim J_{d-1}$, and since
$J_{d-1}\subseteq(J_d:\ell)$, the two spaces would be equal, contradicting $u\in(J_d:\ell)\setminus J_{d-1}$. If
$V=0$, all forms in $J_d$ vanish at $z_\infty$. If $V\ne0$, (ii) applies with $k=d$: either the polynomials
$\rho(f)$, $f\in J_d$, have a common root $s$, and then all $f\in J_d$ vanish at $sz_\infty+z_0\ne0$; or they all have
degree at most $d-1$, and then all $f\in J_d$ vanish at $z_\infty$. Thus the forms in $J_d^\C$, and in particular
those in $J_d^\R$, have a common zero in $\PP^2(\C)$.

\smallskip
This proof, and not the Buchsbaum--Eisenbud argument above, is the one formalized in the repository accompanying the
paper (the modules in \texttt{lean/PNTF/HilbertMiddle/}, with the binary-subspace lemma in \texttt{Binary.lean});
see Section~\ref{sec:discussion}.
\end{remark}

\subsection{Proof of the main theorem}

\begin{proof}[Proof of Theorem~1.1]
Scheiderer's lower bound \cite{Sch} gives $\py(3,2d)\geq d+1$, while Hilbert's theorem gives $\py(3,4)=3$. Let
$d\geq3$ and assume $\py(3,2d)>d+1$. Choose $p\in M'$, $h=\sigma(p)$ as in
Proposition~\ref{prop:constant-rank-lift}, and $L$, $J$, $U$, $N$, and $N^\perp$ as above.

\paragraph{Lifting tangent vectors.}
For $\phi\in N^\perp$, let $L_t$ and $h(t)$ be the curves above. If $u\in J_e$ with $e\leq2d$, choose a $C^1$
curve $u(t)\in I(L_t)_e$ with $u(0)=u$ (possible since $I(L_t)_e$ is the kernel of
$S_e\to S_{2d-e}^*$, $v\mapsto L_t(v\,\cdot)$, which has constant rank). Differentiating
$L_t(u(t)g)=0$ for $g\in S_{2d-e}$ gives
\[
 L(u'(0)g)=-L_0'(ug)=\lambda_\phi(ug).
\]
The perfect pairing determines the class $u'(0)\bmod J_e$ uniquely, so $\beta(u)=u'(0)\bmod J_e$ is well-defined,
linear, and $S$-linear. For $e>2d$ set $\beta=0$. Since $h_k(t)$ lifts $h_k$, we have
\[
 \beta(h_k)=\phi_k.
\]

\paragraph{Applying the index bound.}
For $\phi\in N^\perp$,
\[
 F_W(\phi)=\sum_kL(\phi_k^2)=F(\beta_\phi).
\]
Hence $F_W|_{N^\perp}$ is a pull-back of the form in Theorem~\ref{thm:index-bound}. The forms $h_k$ are independent,
and $J_d$ has a nonvanishing element at every real point because $U$ has no common zero. Thus
\[
 \Pos(F_W|_{N^\perp})\leq(d+1-DT(d))n_+.
\]
On the other hand, Proposition~\ref{prop:boundary-index} gives
\[
 \Pos(F_W|_{N^\perp})=(d+1)n_+.
\]
Since $n_+\geq1$, we obtain $DT(d)\leq0$. By Proposition~\ref{prop:DT}, in the form of consequence (a) of
Remark~\ref{rem:DT-line}, $DT(d)\geq0$, so $DT(d)=0$. By consequence (b) of Remark~\ref{rem:DT-line}, all elements of
$J_d$, and hence all elements of $U\subseteq J_d$, have a common zero in $\PP^2(\C)$. This contradicts (B1). Therefore
$\py(3,2d)=d+1$ for every $d\geq3$, and the case $d=2$ is Hilbert's theorem.
\end{proof}

\begin{remark}
The lifting space has the natural identification
\[
 \Hom_S(J,A)_0\simeq (J_{2d}/(J^2)_{2d})^*.
\]
The condition used in the lifting argument is equivalently $UJ_d=(J^2)_{2d}$. The proof does not use a
classification of degree types, nor a matrix index inequality in three variables.
\end{remark}

\section{Factorization of positive definite binary matrices}\label{sec:factor}

\begin{lemma}[Graded binary factorization]\label{lem:factor}
Let $k_1,\ldots,k_s\geq0$ and let $\Pi=(\Pi_{ij})$ be a Hermitian matrix, where $\Pi_{ij}$ is a binary form of
degree $k_i+k_j$ with complex coefficients. If $\Pi(a)$ is positive definite for every real $a\in\R^2\setminus\{0\}$,
then there is an $s\times s$ matrix $C$ of complex binary forms, with column $i$ of degree $k_i$, such that
$\Pi=C^*C$.
\end{lemma}

Lemma~\ref{lem:factor} is a graded form of the classical matrix Fejér--Riesz (polynomial spectral factorization)
theorem; we include a proof to control the column degrees.

After dehomogenizing at $x_2=1$, any polynomial factor automatically has column $j$ of degree at most $k_j$:
the diagonal entry $\Pi_{jj}(t)t^{-2k_j}$ remains bounded as $t\to\pm\infty$. Thus the homogenized factor has exactly
the required degree bound.

\begin{proof}
We induct on $K=\sum_i k_i$. For $K=0$, take a constant Cholesky factor. Suppose $K\geq1$. The binary form
$\det\Pi$ has a zero $\tau\in\C^2\setminus\{0\}$. It is not proportional to a real vector, since $\Pi$ is positive
definite on nonzero real vectors. Let
\[
 l=\tau_2x_1-\tau_1x_2,
\]
so $l$ and $\bar l$ are not proportional and $l(a)\ne0$ for real $a\ne0$. Choose $v\ne0$ with
$\Pi(\tau)v=0$, let $m=\max\{k_i:v_i\ne0\}$, choose $i_0$ with $v_{i_0}\ne0$ and $k_{i_0}=m$, and scale
$v_{i_0}=1$. The value $m$ is positive, since the constant block indexed by $k_i=0$ is positive definite.

Choose a linear form $\lambda$ with $\lambda(\tau)=1$ and define
\[
 w_i=v_i\lambda^{m-k_i}\quad(v_i\ne0),\qquad w_i=0\quad(v_i=0).
\]
Then $w(\tau)=v$ and $w_{i_0}=1$. The entries of $\Pi w$ vanish at $\tau$, hence are divisible by $l$; by Hermitian
symmetry the entries of $w^*\Pi$ are divisible by $\bar l$, and $w^*\Pi w$ is divisible by $l\bar l$.

Let $E$ be the identity except in column $i_0$, where $E_{i_0i_0}=l$ and $E_{ii_0}=-w_i$ for $i\ne i_0$. Its inverse
has column $w/l$. Define $\Pi'=(E^{-1})^*\Pi E^{-1}$. Divisibility gives a Hermitian matrix of forms, with degrees
corresponding to $k'_{i_0}=m-1$ and $k'_i=k_i$ otherwise. It is positive definite on real nonzero vectors because
$\det E(a)=l(a)\ne0$, and $\sum_i k'_i=K-1$. By induction, $\Pi'=C'^*C'$. Finally,
\[
 \Pi=E^*\Pi'E=(C'E)^*(C'E),
\]
and the $i_0$-th column of $C'E$ has degree $m$ while all other columns retain their prescribed degrees.
\end{proof}

\section{The model four-fold}\label{sec:model}

Let $A=\R^3$, $B=\R^4$, and write $y=(y',y_4)$ with $y'\in\R^3$. Let $R$ be the homogeneous coordinate ring of
\[
 X=\{(x,y)\in\PP(A)\times\PP(B):x\cdot y'=0\}
\]
under the Segre embedding. Thus $R_1$ is the space of bilinear forms modulo $x\cdot y'$ and has dimension $11$,
while $R_2$ has dimension $48$. For a quadratic functional $\Lambda\in R_2^*$ let
\[
 Q_\Lambda(b,b')=\Lambda(bb')\quad\text{on }R_1,
 \qquad K=\ker Q_\Lambda,
 \qquad V=K^\perp\subset R_1^*.
\]
Identifying $R_1^*$ with
\[
 H=\{Z\in\R^{3\times4}:Z_{11}+Z_{22}+Z_{33}=0\},
\]
the cone over $X$ is the rank-one locus in $H$. If $r=\dim V$, then in a basis of $V$ the form $Q_\Lambda$ is represented
by a nondegenerate symmetric matrix $s$.

\begin{theorem}[Theorem F]
Every sum of squares of elements of $R_1$ is a sum of at most seven squares.
\end{theorem}

\begin{corollary}
For the model four-fold, $\py(X)=7$.
\end{corollary}

\begin{proposition}[Four-point lower bound]\label{prop:model-lower-bound}
For the model four-fold, $\py(X)\geq7$.
\end{proposition}

\begin{proof}
Consider the four real points
\[
\begin{aligned}
 z_1&=((1,0,0),(0,1,0,0)),&
 z_2&=((0,1,0),(0,0,1,0)),\\
 z_3&=((0,0,1),(1,0,0,0)),&
 z_4&=((1,1,1),(1,-1,0,1)).
\end{aligned}
\]
They lie on $X$. Let $W\subset R_1$ be the subspace of bilinear forms vanishing at all four points. The exact
calculation in item [LB] of \texttt{verification/core/checkers/extension/lower\_bound.py} gives $\dim W=7$ and proves that
the map $\operatorname{Sym}^2W\to R_2$ is injective. Choose a basis $w_1,\ldots,w_7$ of $W$ and put
$f=\sum_{i=1}^7w_i^2$.

Suppose that $f=\sum_{j=1}^r g_j^2$ with $g_j\in R_1$. At each $z_t$, all summands are real squares and $f(z_t)=0$,
so every $g_j$ vanishes at every $z_t$ and hence belongs to $W$. Write $g_j=\sum_i c_{ij}w_i$ and put
$c_j=(c_{1j},\ldots,c_{7j})^T$. Then $f=\sum_jg_j^2$ gives
$\sum_iw_i^2=\sum_{i,k}(\sum_jc_{ij}c_{kj})w_iw_k$ in $R_2$, and injectivity of
$\operatorname{Sym}^2W\to R_2$ gives the Gram matrix identity
\[
 I_7=\sum_{j=1}^r c_jc_j^T.
\]
Injectivity of $\operatorname{Sym}^2W\to R_2$ makes this Gram matrix unique. Its rank is therefore $7$, whereas
the displayed sum has rank at most $r$. Thus $r\geq7$.
\end{proof}

The upper bound is proved below, while Proposition~\ref{prop:model-lower-bound} supplies the lower bound.

\subsection{Boundary points}

For $r\geq0$ let
\[
 \Phi_r:R_1^r\longrightarrow R_2,\qquad \Phi_r(h)=\sum_{k=1}^rh_k^2,
 \qquad S_r=\operatorname{im}\Phi_r.
\]
The maps are proper, so $S_r$ is closed, and $\Sigma_X=\bigcup_rS_r$.

Assume $S_7\ne\Sigma_X$, and let $r_0\geq7$ be the largest integer with $S_{r_0}\ne\Sigma_X$. The set $S_7$ has
interior points; an explicit seven-tuple gives a surjective differential, and the verification is exact. Hence $S_{r_0}$
has interior points. Since $\operatorname{int}\Sigma_X$ is connected and $S_{r_0}$ is closed,
\[
 M_X=\partial S_{r_0}\cap\operatorname{int}\Sigma_X
\]
separates the interior and has dimension $47$. Every point of $M_X$ has a critical $r_0$-term representation. By
semialgebraic Sard theory, the set $M_X'$ of points admitting a representation $h$ with differential rank $47$ still
has dimension $47$.

Fix $(P,h)\in M_X'$, let $U=\langle h_1,\ldots,h_{r_0}\rangle$, and choose $\Lambda$ with kernel $UR_1$.

\paragraph{F1. Second order and rank.}
The form
\[
 a\longmapsto\Lambda\!\left(\sum_ka_k^2\right)
\]
is semidefinite on the syzygy space
\[
 \operatorname{Syz}=\left\{a:\sum_ka_kh_k=0\right\}.
\]
Choose the sign so it is nonpositive. Indeed, if it took both signs, write a nearby target as
$P+\delta_T+\lambda E$ with $\delta_T\in\ker\Lambda$ and $\Lambda(E)=1$. On a complement of the syzygies the linear
part of the differential is an isomorphism onto $\ker\Lambda$. The implicit function theorem gives two branches
through $h+s a^\pm$, and their $E$-coordinates have the form
\[
  g_\pm(s)=s^2\Lambda\!\left(\sum_k(a_k^\pm)^2\right)
 +O(s|\delta_T|+|\delta_T|^2+s^3).
\]
Both branches coincide at $s=0$, so $g_+(0)=g_-(0)$. For fixed small $s$ the intermediate value theorem would then make $\Phi_{r_0}$ open at $h$, contradicting
$P\in\partial S_{r_0}$. Thus the sign is fixed.

Since $\Lambda(P)=0$ and $P\in\operatorname{int}\Sigma_X$, neither $\Lambda$ nor $-\Lambda$ is nonnegative on
$\Sigma_X$, so $Q_\Lambda$ is indefinite. The $h_k$ are independent: otherwise rotate to $h_{r_0}=0$, and the
syzygy vectors supported in the last component would force $Q_\Lambda\leq0$. Therefore
\[
 \dim U=r_0,\qquad r=\dim V=11-\dim K\leq11-r_0\leq4,
 \qquad KR_1=\ker\Lambda.
\]

Finally, $V(\C)$ contains no rank-one matrix. If it did, it would give a point $z\in X(\C)$ at which every element of
$K$ vanishes. Then $KR_1$ would be the hyperplane of forms vanishing at $z$, so $\Lambda$ would be proportional to
evaluation at $z$. Reality would make $z$ real and $Q_\Lambda$ semidefinite, a contradiction.

\paragraph{F2. Commuting operators.}
Bisymmetry means that $\Lambda(x_i y_jx_k y_l)$ is symmetric in $(i,k)$ and in $(j,l)$. For
$a\in A^*$ and $\beta\in B^*$ define
\[
 W(a):V\to B,\quad W(a)(Z)=Z^Ta,\qquad
 Y(\beta):V\to A,\quad Y(\beta)(Z)=Z\beta.
\]
In particular, $W(a)sW(a')^T$ and $Y(\beta)sY(\beta')^T$ are symmetric for all
$a,a'\in A^*$ and $\beta,\beta'\in B^*$.
Let $I\subset B$ have dimension $\dim V$ and contain $Z^Ta$ for every $Z\in V$ and $a\in A^*$; in particular one
may take $I=B$ when $r=4$. If some $W(a_0):V\to I$
is bijective, put $N_a=W(a_0)^{-1}W(a)$. Bisymmetry of $\Lambda$ gives
\[
 N_a s=sN_a^T,
 \qquad N_aN_{a'}s=N_{a'}N_as.
\]
Thus the $N_a$ commute and have a common complex eigenvector $u$. The eigenvalue is a linear form $\mu(a)$, and
\[
 Z(u)^Ta=W(a)u=\mu(a)W(a_0)u,
\]
so $Z(u)$ has rank one, contrary to F1. The same argument applies to slices $Y(\beta):V\to A$ when $r=3$.

\paragraph{F3. Rank two is impossible.}
If $r=2$ and some $W(a_0)$ is injective, symmetry gives $\operatorname{im}W(a)\subset I=\operatorname{im}W(a_0)$ for
all $a$, so F2 applies. If no $W(a)$ is injective, every $a$ annihilates a nonzero $Z\in V(\C)$ from the left.
But each nonzero $Z\in V(\C)$ has rank at least two, so its left kernel has dimension at most one, and the left
kernels of a two-dimensional space cannot cover $A^*\otimes\C$.

\paragraph{F4. Rank three is impossible.}
Let $r=3$. If some $Y(\beta)$ is invertible, F2 applies. Suppose all are singular. If a generic $Y(\beta')$ has
rank two, let $u(\beta')$ span its kernel, $a(\beta')$ its left kernel, and let $\nu(\beta')\in V^*$ be the dual of
$u(\beta')$ under $s$. The bisymmetric form implies
\[
 Y(\beta)^Ta(\beta')\in\R\nu(\beta')\quad\text{for every }\beta.
\]
Thus $W(a(\beta'))$ has rank at most one. Write $W(a(\beta'))=\theta\otimes\nu(\beta')$. Since
$a(\beta')^TZ\beta'=0$ for $Z\in V$, we have $\theta\cdot\beta'=0$. If the span of the $a(\beta')$ has dimension one, all matrices have a
common left kernel, and a $2\times3$ matrix-space argument gives a rank-one matrix. If the span has dimension three,
choose independent $a_1,a_2,a_3$ with $W(a_i)=\theta_i\otimes\nu_i$ and a nonzero $u\in V$ with
$\nu_1(u)=\nu_2(u)=0$. Then $a_1^TZ(u)=a_2^TZ(u)=0$, so $Z(u)$ has rank one. If the span has dimension two,
the rank-one slices have either a common $\nu$, giving a rank-one matrix directly, or a common $\theta_0$,
which is impossible since $\theta_0\cdot\beta'=0$ for generic $\beta'$.
The map $\beta'\mapsto[a(\beta')]$ is rational on the relevant irreducible parameter space, so its image is
irreducible and spans the indicated subspace. Thus the rank-one conclusion holds on the whole span, or three
independent image points can be chosen as above.
If the generic rank is at most one, the incidence of pairs $(\beta,Z)$ with $Z\beta=0$ has dimension at least four,
whereas nonzero matrices of rank at least two give dimension at most three. Thus rank three is impossible.

\paragraph{F5. Rank four forces a common kernel.}
Let $r=4$. If some $W(a)$ is invertible, F2 applies. Assume all slices are singular. If a generic slice has rank three,
the same kernel-and-left-kernel argument as in F4 gives slices $Y(\beta)$ of rank at most one. If the span of the
corresponding $\beta$'s has dimension one, it is a common kernel $\beta_0$. If it has dimension at least three, a
nonzero vector in the common kernel of three $\nu$'s gives a rank-one matrix. If it has dimension two, either there is
a zero slice, giving the common kernel, or the slices have a common $\nu$ (again giving rank one) or a common row vector
(contradicting genericity). If the generic rank is at most two, every element of $V(\C)$ has rank exactly two and its
left kernel defines a morphism $\PP^3\to\PP^2$, which is constant. Hence $V$ lies in a $2\times4$ matrix space, whose
projective $3$-plane meets the rank-one locus. In every case there is a common nonzero $\beta_0\in B^*$ with
\[
 Z\beta_0=0\qquad(Z\in V).
\]
The analogous rational map from a generic slice to its left kernel gives the same justification in the dimension-two
and dimension-three alternatives. The common kernel is defined over $\R$, so $\beta_0$ may be chosen real.

\paragraph{F6. The special position.}
Let $V_b$ be the set of four-dimensional spaces $V\subset H$ killed by some
$\beta_0=(\beta_0',0)$. The possible $\beta_0$ form a $\PP^2$, and, for fixed $\beta_0$, the matrices in $H$ killed by
$\beta_0$ form an eight-dimensional space. Consequently
\[
 \dim V_b\leq2+\dim\Gr(4,8)=18.
\]

\paragraph{F7. The general position.}
Suppose $\beta_0=(\beta_0',c)$ with $c\ne0$. An automorphism of $X$ changes coordinates so that $\beta_0$ is a
multiple of $y_4$. Then $x_iy_4\in K$ and $V$ consists of matrices $(Z'\mid0)$ with $Z'$ traceless. Since
$\dim U=7=\dim K$, we have $U=K$. Take the basis
\[
 e=(x_1y_4,x_2y_4,x_3y_4,b_1,b_2,b_3,b_4),
 \qquad h_k=\sum_lC_{kl}e_l,
 \qquad P_m=(C^TC)^{-1}.
\]
For a triple $w$ of linear forms in $y$, the tuple $(x\times w,0,0,0,0)$ is a syzygy; its $y_4$-parts vanish modulo
$K$ because $x_iy_4\in K$. If $P_{m,3}$ denotes the upper-left $3\times3$ block of $P_m$, F1 gives
\[
 \Lambda\bigl((x\times w)^T P_{m,3}(x\times w)\bigr)\leq0.
\]
Replacing $x$ by $gx$ and $y'$ by $g^{-T}y'$ with $g=P_{m,3}^{1/2}$, an automorphism of $X$ and using
$(gu)\times(gv)=\det(g)g^{-T}(u\times v)$, the second-order inequality becomes
\[
   \Lambda\bigl(|x\times w(y')|^2\bigr)\leq0
 \quad\text{for every triple }w. \tag{6.1}\label{eq:cross}
\]
Let $Q_b$ be the induced nondegenerate form on $R_1/K$, with inertia $(n_+,n_-)$, so $n_++n_-=4$ and
$n_+,n_-\geq1$. On three copies put $F=Q_b\oplus Q_b\oplus Q_b$. Let
\[
 n(w)=(x\times w)\bmod K,
 \qquad n'(l)=(x_1l,x_2l,x_3l)\bmod K.
\]
The inequality \eqref{eq:cross} gives $F\leq0$ on the image $N$ of $n$, and the same inequality gives $F\leq0$ on
the image $N'$ of $n'$. Moreover $N$ and $N'$ are orthogonal. Hence
\[
 \dim(N+N')\leq3n_-\leq9.
\]
The map $n'$ is injective, since otherwise $V$ would lie in a $3\times2$ matrix space whose projective $3$-plane
meets the rank-one locus. If $n$ were injective, then $\dim N=9$, so $N'\subset N$ and orthogonality would imply
$\Lambda(|x|^2l^2)=0$ for all $l$. It would follow that $Q_\Lambda$ is nonnegative on all bilinear forms, contrary
to F1. Therefore some nonzero $\omega$ satisfies
\[
 Z'\omega^T\text{ is symmetric for every }(Z'\mid0)\in V.
\]
Equivalently, there is a nonzero $3\times3$ matrix $\Theta$ such that
\[
 Z'\Theta\text{ is symmetric for every }(Z'\mid0)\in V. \tag{6.2}\label{eq:theta}
\]
For a fixed $\Theta$ of rank three, two, or one, the space of traceless $Z'$ satisfying \eqref{eq:theta} has dimension
five, five, or six, respectively. The corresponding families of $\Theta$ have dimensions eight, seven, and four
in $\PP^8$. Allowing the three-dimensional coordinate change gives
\[
 \dim V_a\leq3+\max\{8+4,7+4,4+8\}=15\leq18.
\]

\paragraph{F8. Conclusion.}
If $r_0\geq8$, F1 gives rank at most three, contradicting F3, F4, and indefiniteness. Hence $r_0=7$ and $r=4$.
By F5--F7 every point of $M_X'$ lies in the image of $\operatorname{Sym}^2(V^\perp)$ for some
$V\in V_a\cup V_b$. This image has dimension at most $28$, so
\[
 \dim M_X'\leq18+28=46<47,
\]
contradicting $\dim M_X'=47$. Thus $S_7=\Sigma_X$, proving the upper bound.
Proposition~\ref{prop:model-lower-bound} proves the lower bound $\py(X)\geq7$ and hence the equality.
\qed

\begin{remark}
For a general four-dimensional space of traceless $3\times3$ matrices, the nine $2\times2$ minors span a hyperplane
of quadrics and the apolar quadric gives a functional of the type used in F7. This explains why the general-position
family has the dimension needed in the final count. The lower-bound witness can be taken to vanish at four general real
points of $X$.
\end{remark}

\section{Discussion and verification}\label{sec:discussion}
The proof of the main theorem is entirely symbolic apart from the quoted results of \cite{BDS} and standard
facts about codimension-three Gorenstein ideals. All file paths quoted in this paper are relative to the root of
the repository \url{https://github.com/erenup/bds-ternary-pythagoras-numbers}, which holds the verification
scripts and the Lean sources. The exact scripts accompanying this paper check the linear algebra,
the Hilbert-function identity in Proposition~\ref{prop:DT}, the binary factorization identity on an explicit example,
the Tor counts, and the exact index inequalities on representative complete-intersection and non-complete-intersection
examples. These checks are implemented in \texttt{verification/core/checkers/baseline/BASELINE\_CHECKER.py} and
\texttt{verification/core/checkers/final/FINAL\_CHECKER.py}. The model four-fold finite identities are checked by
\texttt{verification/core/checkers/extension/EXTENSION\_CHECKER.py}, and the four-point lower bound is checked by
\texttt{verification/core/checkers/extension/lower\_bound.py}. The enumeration of degree types through degree $14$ in the
extension checker is not used in this paper. The F6 and F7 arguments are proved in the text and are not checked by a
script. These checks are evidence for the displayed finite computations;
the written arguments, rather than numerical output, establish the theorems.

Theorems~1.1 and~1.2 are formalized in the proof assistant Lean~4~\cite{Lean4}, using the Mathlib
library~\cite{mathlib}; the source files and the instructions for checking them are in the repository accompanying
this paper, \url{https://github.com/erenup/bds-ternary-pythagoras-numbers}. The formal statements \texttt{PNTF.py\_eq} and \texttt{PNTF.Fourfold.model\_fourfold} assert
$\py(3,2d)=d+1$ for every $d\geq2$ and $\py(X)=7$, with $\py$ defined as in the introduction. For the model
four-fold, the formal statement concerns the ring $R=\bigoplus_k\R[x,y]_{(k,k)}/(q)_{(k,k)}$, where
$\R[x,y]=\R[x_1,x_2,x_3,y_1,\ldots,y_4]$ is bigraded by the degrees in $x$ and in $y$ and $q=x_1y_1+x_2y_2+x_3y_3$ (only
$R_1$, $R_2$ and the multiplication $R_1\times R_1\to R_2$ enter); that $R$ is the homogeneous coordinate ring of $X$
under the Segre embedding, the ideal of $X$ being generated by $q$, is the standard identification, which the
formalization takes as the definition and does not prove. Both proofs are checked by the Lean kernel; they contain no
unproved step, and the only axioms they use are propositional extensionality, the axiom of choice and the soundness
of quotients. No result from the literature is an input of the formal proofs: the boundary properties (B1)--(B4),
Hilbert's theorem on ternary quartics, the lower bound $\py(3,2d)\geq d+1$, the facts from semialgebraic geometry
used in Sections~\ref{sec:main-proof} and~\ref{sec:model} (the Tarski--Seidenberg theorem, the dimension of unions,
closures and images of semialgebraic sets, and the semialgebraic Sard theorem), and the exact finite computations of
Section~\ref{sec:model} are all proved there.

The formal proof of Theorem~1.1 differs from the text mainly as follows. Proposition~\ref{prop:DT} enters only through the
consequences (a) and (b) of Remark~\ref{rem:DT-line}, with the proof given there: the formal statements are (a) and
(b), not the assertions of Proposition~\ref{prop:DT} on the generators of $J$, and the Buchsbaum--Eisenbud structure
theorem and the codimension of determinantal varieties are neither formalized nor assumed in the formal proofs of
Theorems~1.1 and~1.2. The boundary argument is carried out
for every $d\geq2$, so that Hilbert's theorem is the case $d=2$, and the lower bound is proved with the form
$\sum_{i=0}^dq_i^2$, where $q_i=\prod_{k\ne i}(k^2x_1-kx_2+x_3)$, by the argument of
Proposition~\ref{prop:model-lower-bound} applied to the $\binom{d+1}2$ intersection points of the lines
$k^2x_1-kx_2+x_3=0$, $0\leq k\leq d$. In (B1), the absence of common zeros in $\PP^2(\C)$ is deduced from
$\ker L=\hh$ and (B3), without a genericity argument, as at the end of F1. The generic point of $M$ is chosen in a
smooth graph chart of $M$ that avoids the closure of
$\operatorname{im}\Phi_d\setminus\overline{\operatorname{int}(\operatorname{im}\Phi_d)}$ and over which every
representation $p=\Phi_d(h)$ satisfies $\rank d\Phi_d(h)=N_{2d}-1$; of the results of real algebraic geometry,
only the Tarski--Seidenberg theorem is needed to obtain such a chart, and in the proof of
Proposition~\ref{prop:constant-rank-lift} the local constancy of $\dim(U_pJ(p)_d)$ and of the rank of $\gamma$ is not
needed. In the formal proof of Theorem~1.2, in particular, the generic-rank and
incidence arguments of F3--F5 are replaced by elementary linear algebra, F7 is carried out in the original
coordinates, and the count of F6--F8 is replaced by a covering of the union of the images of
$\operatorname{Sym}^2(V^\perp)$, $V\in V_a\cup V_b$, by finitely many images of polynomial maps in at most $46$
variables.

The three-variable matrix strengthening of the binary index lemma is false. This is why the proof uses a pencil of
two linear forms at the crucial point and does not replace it by a matrix inequality in three variables (an exact
counterexample: $L\in S_6^*$ with $\Pos(Q_L)=1$ and a $3\times2$ matrix with rows $l_jv_j^T$, where $l_j$ are
linear in $x_1,x_2,x_3$ and $v_j\in\mathbb Z^2$, has inertia $(3,9,0)>2$; item [NC3] of the final checker).

\section*{Statements and Declarations}
\paragraph{Funding.}
The research of Wenqi Zhu was supported by the Engineering and Physical Sciences Research Council under grant
EP/Y028872/1, \emph{Mathematical Foundations of Intelligence: An ``Erlangen Programme'' for AI}.

\paragraph{Competing interests.}
The authors declare no competing interests.

\paragraph{Data availability.}
The exact verification scripts and the Lean source files accompany this paper in its repository,
\url{https://github.com/erenup/bds-ternary-pythagoras-numbers}.

\paragraph{Use of generative AI and AI-assisted technologies.}
During the preparation of this work, the authors used AI tools (Codex and Claude Code) to generate candidate constructions and code, perform computations, draft mathematical arguments, and improve the readability of the text. After using these tools, the authors reviewed and edited the content as needed and take full responsibility for the content of the publication.

\bibliographystyle{plainnat}
\bibliography{refs}
\end{document}